\documentclass[11pt,a4paper]{article}
\usepackage[T1]{fontenc}
\usepackage[utf8]{inputenc}
\usepackage{lmodern}
\usepackage{amsmath,amssymb,amsthm}
\usepackage[a4paper,left=27mm,right=27mm,top=24mm,bottom=26mm]{geometry}
\usepackage{enumitem}
\usepackage{tikz}
\usepackage[unicode,colorlinks=true,linkcolor=blue!45!black,citecolor=blue!45!black,urlcolor=blue!45!black]{hyperref}

\newcommand{\D}{\mathbb{D}}
\newcommand{\T}{\mathbb{T}}
\newcommand{\CC}{\mathbb{C}}
\newcommand{\PP}{\mathbb{P}}
\newcommand{\EE}{\mathbb{E}}
\newcommand{\eps}{\varepsilon}
\DeclareMathOperator{\supp}{supp}

\theoremstyle{plain}
\newtheorem{theorem}{Theorem}[section]
\newtheorem{proposition}[theorem]{Proposition}
\newtheorem{lemma}[theorem]{Lemma}

\theoremstyle{definition}
\newtheorem{definition}[theorem]{Definition}
\newtheorem{remark}[theorem]{Remark}
\numberwithin{equation}{section}

\begin{document}

\begin{center}
{\Large\bfseries A criterion for the concentration of zeros\\[3pt]
of orthogonal polynomials on the unit circle,\\[3pt]
and random Verblunsky coefficients\par}

\medskip
{\large Dmitry Zaporozhets\footnote{The research was supported by the Ministry of Science and Higher Education of the Russian Federation as part of a scientific project under agreement No.~075-15-2025-013.}}

\smallskip
{\small St.~Petersburg Department of V.~A.~Steklov Mathematical Institute\\
of the Russian Academy of Sciences, Fontanka 27, St.~Petersburg, 191023, Russia\\[2pt]
St.~Petersburg State University, Universitetskaya nab.~7/9, St.~Petersburg, 199034, Russia\\[2pt]
E-mail: \texttt{zap1979@gmail.com}}
\end{center}

\begin{abstract}
Let $\Phi_n$ be the monic orthogonal polynomials of a nontrivial probability measure on the unit circle $\T$, and let $(\alpha_n)_{n\ge0}$ be its Verblunsky coefficients. All the zeros of $\Phi_n$ lie in the unit disc. We prove the following criterion: the zeros concentrate at $\T$ (that is, for every $r<1$ the proportion of zeros in the disc $\{|z|\le r\}$ tends to zero) if and only if there is a sequence of indices $l_n\sim n$ such that $\log(1/|\alpha_{l_n}|)=o(n)$. An explicit bound for the number of zeros in the disc $\{|z|\le r\}$, valid for every $n$, is also given. As an application, we show that for independent random Verblunsky coefficients such that $\inf_n\PP[|\alpha_n|>\delta]>0$ for some $\delta>0$ (in particular, for independent identically distributed coefficients that are not almost surely zero), the number of zeros in the disc $\{|z|\le r\}$ is almost surely $O(\log n)$ for every $r<1$. The criterion also implies Simon's conjecture: for every stationary ergodic sequence of Verblunsky coefficients that are not almost surely zero, the density of zeros exists almost surely as a non-random measure on $\T$.
\end{abstract}



\section{Introduction}

\subsection{Orthogonal polynomials on the unit circle}

Let $\D=\{z\in\CC:\ |z|<1\}$ be the unit disc, and let $\T=\{z\in\CC:\ |z|=1\}$ be the unit circle. Let $\mu$ be a probability measure on $\T$ with infinite support; such measures are called \emph{nontrivial}. Let $\Phi_n$, $n\ge0$, be the monic orthogonal polynomials of $\mu$: $\Phi_n(z)=z^n+\dots$ and
\[
\int_{\T}\Phi_n(z)\,\overline{z^k}\,\mu(dz)=0,\qquad k=0,1,\dots,n-1.
\]
These polynomials satisfy the Szeg\H{o} recursion
\begin{equation}\label{eq:szego}
\Phi_{n+1}(z)=z\,\Phi_n(z)-\overline{\alpha_n}\,\Phi_n^*(z),\qquad
\Phi_{n+1}^*(z)=\Phi_n^*(z)-\alpha_n\,z\,\Phi_n(z),\qquad n\ge0,
\end{equation}
where $\Phi_n^*(z):=z^n\,\overline{\Phi_n(1/\bar z)}$ is the reversed polynomial of $\Phi_n$, and the numbers
\[
\alpha_n=-\overline{\Phi_{n+1}(0)},\qquad n\ge0,
\]
lie in $\D$ and are called the \emph{Verblunsky coefficients} of $\mu$ (the names ``reflection coefficients'', ``Schur parameters'' and ``circular parameters'' are also used in the literature). By Verblunsky's theorem \cite{Ver}, \cite[Theorem~1.7.11]{Sim1}, the map $\mu\mapsto(\alpha_n)_{n\ge0}$ is a bijection from the set of nontrivial probability measures on $\T$ onto the set of all sequences of points of $\D$. Therefore, everywhere below $(\alpha_n)_{n\ge0}$ is an arbitrary sequence of points of $\D$, and $\Phi_n$ are the polynomials built from it by \eqref{eq:szego}, starting with $\Phi_0=\Phi_0^*\equiv1$. The theory of orthogonal polynomials on the unit circle is presented in the monographs by Szeg\H{o} \cite{Sz}, Geronimus \cite{Ger} and Simon \cite{Sim1,Sim2}; see also the survey \cite{SimFoot}.

We denote by $\log$ the natural logarithm, with $\log(1/0)=+\infty$. The notation $l_n\sim n$ means that $l_n/n\to1$ as $n\to\infty$.

\subsection{Zeros and their concentration at the circle}

All the zeros $z_{n,1},\dots,z_{n,n}$ of $\Phi_n$ (listed with multiplicities) lie in $\D$ \cite{Sim1,Sz}. Conversely, every monic polynomial with all its zeros in $\D$ is an orthogonal polynomial of some nontrivial probability measure on $\T$ (see Section~\ref{ss:location}). In contrast to the zeros of polynomials orthogonal on an interval of the real line, the zeros of $\Phi_n$ do not have to approach the support of the measure: for the normalized Lebesgue measure $m_{\T}$ on the circle we have $\Phi_n(z)=z^n$, and all the zeros are at the origin. In this paper we study the following question: when do the zeros of $\Phi_n$ approach the unit circle? Put
\[
N_n(r):=\#\bigl\{k:\ |z_{n,k}|\le r\bigr\},\qquad0\le r<1.
\]

\begin{definition}\label{def:conc}
We say that the zeros of $\Phi_n$ \emph{concentrate at $\T$} if for every $r\in[0,1)$ we have $N_n(r)=o(n)$ as $n\to\infty$.
\end{definition}

In other words, the proportion of zeros in any fixed disc $\{|z|\le r\}$, $r<1$, tends to zero.

A classical sufficient condition for concentration is given by Vieta's formula:
\begin{equation}\label{eq:vieta}
\prod_{k=1}^{n}|z_{n,k}|=|\Phi_n(0)|=|\alpha_{n-1}|.
\end{equation}
All the factors on the left are less than one, so $|\alpha_{n-1}|\le r^{N_n(r)}$, that is,
\begin{equation}\label{eq:vietabound}
N_n(r)\le\frac{\log(1/|\alpha_{n-1}|)}{\log(1/r)}\,,\qquad0<r<1.
\end{equation}
Hence, if
\begin{equation}\label{eq:vietacond}
|\alpha_{n-1}|^{1/n}\to1,\qquad\text{that is,}\qquad\log\frac1{|\alpha_{n-1}|}=o(n),
\end{equation}
then the zeros concentrate at $\T$. The known results on the concentration of zeros are based on this observation (see Sections~\ref{ss:sufficient} and~\ref{ss:density}). However, condition \eqref{eq:vietacond} is far from being necessary. Formula \eqref{eq:vieta} controls only the product of the moduli of the zeros, and a single zero near the origin can make this product small.

\subsection{Main results}

Our main result is a necessary and sufficient condition for the concentration of zeros.

\begin{theorem}\label{thm:main}
Let $(\alpha_n)_{n\ge0}$ be an arbitrary sequence of points of $\D$. The following conditions are equivalent:
\begin{enumerate}[label=\textup{\arabic*)}]
\item for every $r\in[0,1)$ we have $N_n(r)=o(n)$ as $n\to\infty$;
\item there exists a sequence of indices $l_n\sim n$ such that $\log\dfrac1{|\alpha_{l_n}|}=o(n)$ as $n\to\infty$.
\end{enumerate}
\end{theorem}

\begin{figure}[ht]
\centering
\def\zerosA{(0.0000,0.0000),(0.9952,-0.0197),(-0.9997,-0.0249),(0.9984,-0.0550),(-0.9972,0.0744),(0.9947,0.1030),(0.9835,-0.1809),(-0.9830,0.1835),(-0.9815,-0.1913),(-0.9760,-0.2178),(-0.9751,0.2219),(0.9717,0.2362),(0.9678,0.2518),(0.9525,-0.3044),(-0.9341,-0.3569),(0.9045,0.3723),(-0.9241,0.3820),(0.9018,-0.4321),(0.8899,0.4561),(-0.8759,-0.4825),(0.8723,0.4874),(0.8635,-0.4888),(-0.8664,0.4993),(-0.8495,0.5276),(0.8404,-0.5420),(-0.8165,0.5749),(0.7993,-0.6009),(0.7912,0.6072),(-0.7916,-0.6110),(0.7662,0.6425),(0.7346,-0.6784),(-0.4980,0.6954),(0.7105,0.7037),(-0.6945,-0.7195),(-0.6921,0.7218),(-0.0007,0.7296),(-0.6086,-0.7709),(-0.5753,0.8179),(0.4993,0.8209),(0.5609,0.8272),(-0.5410,0.8410),(0.5404,-0.8414),(-0.3531,-0.8419),(0.5288,0.8481),(0.5288,-0.8486),(-0.4555,-0.8879),(0.3203,0.9473),(-0.3092,0.9505),(0.3067,-0.9518),(0.2739,-0.9531),(-0.2925,-0.9563),(-0.2118,-0.9578),(0.1988,0.9800),(0.1234,0.9914),(-0.1261,-0.9919),(-0.1048,0.9945),(-0.0898,-0.9960),(0.0694,0.9973),(0.0458,-0.9989),(-0.0161,-0.9999)}
\def\zerosB{(0.3913,-0.0151),(-0.5201,-0.0335),(0.9983,-0.0547),(-0.9972,0.0744),(0.9945,0.1030),(0.1677,-0.1248),(-0.9731,-0.1341),(-0.9518,0.1611),(-0.3003,0.1724),(0.3301,0.1747),(-0.3225,-0.1751),(0.9828,-0.1804),(-0.9830,0.1835),(0.2844,-0.1947),(-0.9760,-0.2175),(-0.2939,0.2314),(0.9706,0.2366),(0.9677,0.2518),(-0.1837,-0.2757),(-0.0611,0.3019),(0.9525,-0.3044),(0.1347,0.3336),(0.0986,-0.3499),(-0.9341,-0.3569),(-0.0948,-0.3659),(0.4569,0.3730),(-0.9241,0.3820),(0.9018,-0.4321),(0.8899,0.4561),(-0.8759,-0.4825),(0.8642,0.4931),(-0.8664,0.4993),(-0.8491,0.5276),(0.8404,-0.5420),(0.0349,0.5683),(0.7936,-0.5989),(-0.7916,-0.6110),(0.7667,0.6418),(0.7061,-0.6580),(0.7111,0.7019),(-0.6945,-0.7195),(-0.6921,0.7218),(0.4898,-0.7645),(-0.5753,0.8179),(0.5598,0.8233),(-0.5410,0.8410),(0.5404,-0.8414),(0.5286,0.8463),(-0.1765,0.8486),(-0.4478,-0.8792),(0.3203,0.9473),(0.3067,-0.9518),(-0.2925,-0.9563),(0.1988,0.9800),(-0.1271,-0.9904),(0.0828,0.9937),(-0.1048,0.9945),(-0.0898,-0.9960),(0.0458,-0.9987),(-0.0163,-0.9992)}
\begin{tikzpicture}[scale=2.05]
\fill[gray!7] (0,0) circle (1);
\draw[gray!55] (-1.12,0) to (1.12,0) (0,-1.12) to (0,1.12);
\draw[densely dashed,blue!70!black] (0,0) circle (0.7);
\draw[thick] (0,0) circle (1);
\foreach \p in \zerosA \fill[red!75!black] \p circle (0.95pt);
\node[font=\small] at (0,-1.3) {(a)};
\end{tikzpicture}
\hspace{1.2cm}
\begin{tikzpicture}[scale=2.05]
\fill[gray!7] (0,0) circle (1);
\draw[gray!55] (-1.12,0) to (1.12,0) (0,-1.12) to (0,1.12);
\draw[densely dashed,blue!70!black] (0,0) circle (0.7);
\draw[thick] (0,0) circle (1);
\foreach \p in \zerosB \fill[red!75!black] \p circle (0.95pt);
\node[font=\small] at (0,-1.3) {(b)};
\end{tikzpicture}
\caption{The zeros of $\Phi_{60}$ for two sequences of Verblunsky coefficients; the dashed line is the circle $\{|z|=0.7\}$. In both cases the coefficients $\alpha_0,\dots,\alpha_{44}$ have modulus $\frac12$ and independent uniformly distributed arguments. (a)~The same holds for $\alpha_{45},\dots,\alpha_{58}$, and only the last coefficient is tiny: $|\alpha_{59}|=10^{-12}$. The product of the moduli of the zeros is $10^{-12}$, and Vieta's formula gives only the useless bound $N_{60}(0.7)\le77$; in fact a single zero lies in the disc $\{|z|\le0.7\}$, at distance about $2\cdot10^{-12}$ from the origin. (b)~The last fifteen coefficients are small: $|\alpha_{59-i}|=e^{-(15-i)}$, $i=0,\dots,14$, and exactly fifteen zeros lie in the disc $\{|z|\le0.7\}$. The numbers of zeros refer to the realizations of the arguments shown in the figure.}
\label{fig:zeros}
\end{figure}
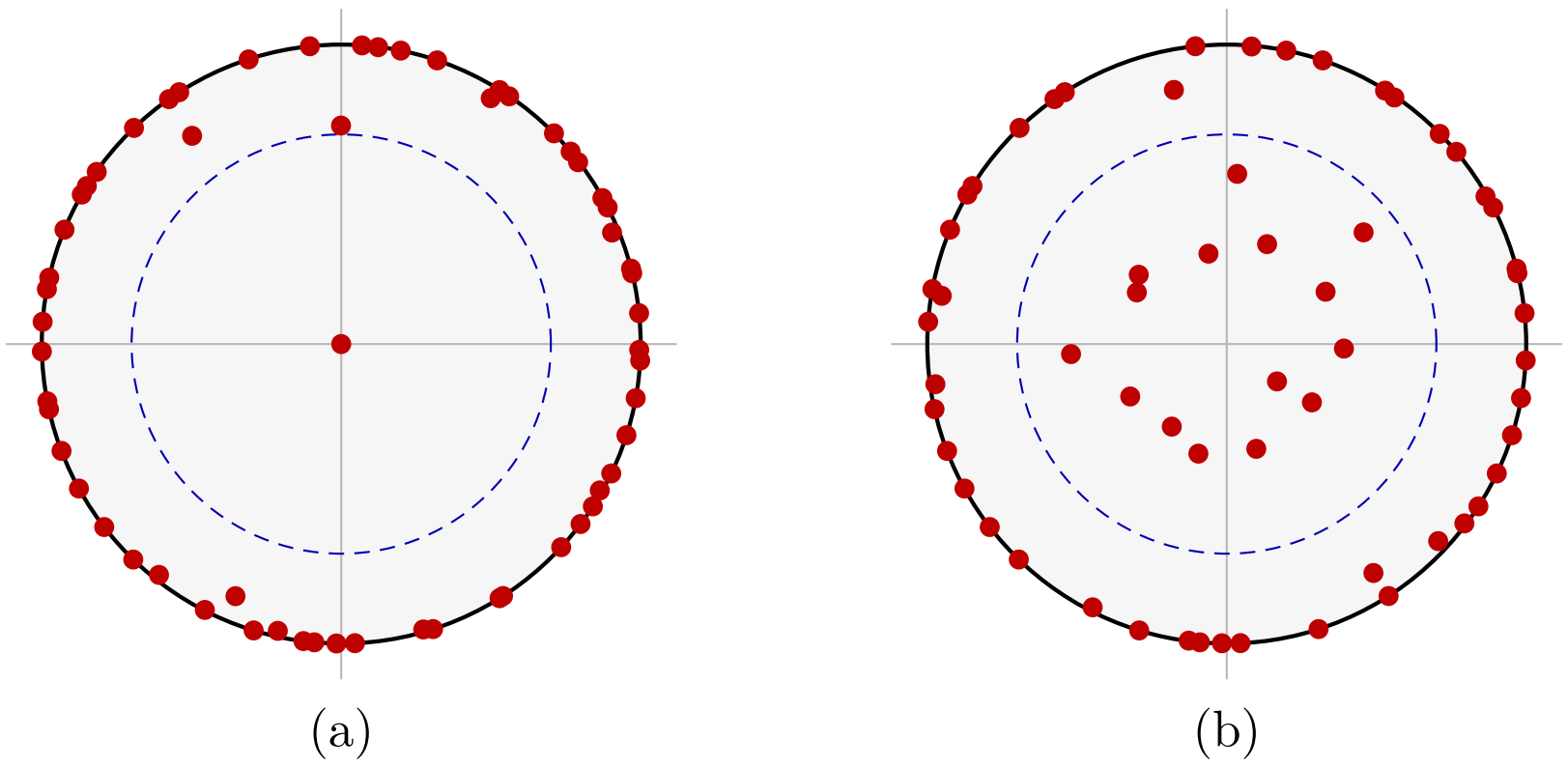

Condition 2) says that among the Verblunsky coefficients with indices close to $n$, that is, in the ``recent past'', there is one which is not exponentially small. The sufficient condition \eqref{eq:vietacond} is the special case $l_n=n-1$. The point of Theorem~\ref{thm:main} is that the last coefficient alone decides nothing: it may be arbitrarily small or even equal to zero, so that the bound \eqref{eq:vietabound} gives nothing, and yet the zeros concentrate at $\T$ (Figure~\ref{fig:zeros}\,(a)). Figure~\ref{fig:zeros}\,(b) illustrates the opposite situation: the last fifteen coefficients are all small, and fifteen zeros stay in the disc $\{|z|\le0.7\}$ bounded by the dashed circle.

The fact that condition 2) implies condition 1) has a quantitative form, which is valid for every $n$ and for every sequence of Verblunsky coefficients.

\begin{proposition}\label{prop:quant}
For any $r\in[0,1)$, $n\ge1$ and $j\in\{0,1,\dots,n-1\}$ such that $\alpha_j\ne0$,
\begin{equation}\label{eq:quant}
N_n(r)\le\Bigl(\log\frac1q\Bigr)^{-1}\Bigl((n-1-j)\log4+\log\frac1{|\alpha_j|}\Bigr),\qquad q=\frac{1+2r}{2+r}\,.
\end{equation}
\end{proposition}

In contrast to \eqref{eq:vietabound}, the bound \eqref{eq:quant} leaves us the choice of the index $j$. For instance, for the polynomial of Figure~\ref{fig:zeros}\,(a) we have $|\alpha_{59}|=10^{-12}$ and $|\alpha_{58}|=\frac12$; the bound \eqref{eq:vietabound} gives $N_{60}(0.7)\le77$, and the bound \eqref{eq:quant} with $j=58$ gives $N_{60}(0.7)\le17$ (in fact $N_{60}(0.7)=1$).

We turn to random Verblunsky coefficients. Proposition~\ref{prop:quant} implies the following theorem.

\begin{theorem}\label{thm:random}
Let $\alpha_0,\alpha_1,\dots$ be independent random variables with values in $\D$, and suppose that for some $\delta>0$ and $p>0$
\begin{equation}\label{eq:delta}
\PP\bigl[|\alpha_n|>\delta\bigr]\ge p\qquad\text{for all }n\ge0.
\end{equation}
In particular, this condition holds if the $\alpha_n$ are independent and identically distributed \textup{(}i.i.d.\textup{)} and $\PP[\alpha_0=0]<1$. Then almost surely for every $r\in(0,1)$
\[
N_n(r)=O_r(\log n),\qquad n\to\infty
\]
\textup{(}the subscript $r$ indicates that the constant in $O$ depends on $r$\textup{)}. In particular, almost surely the zeros of $\Phi_n$ concentrate at $\T$.
\end{theorem}

We emphasize that there are no moment conditions in Theorem~\ref{thm:random}. For comparison, in the case of i.i.d.\ coefficients Vieta's condition \eqref{eq:vietacond} holds almost surely if and only if
\begin{equation}\label{eq:logmoment}
\EE\log\frac1{|\alpha_0|}<\infty
\end{equation}
(see Remark~\ref{rem:compare}). Theorem~\ref{thm:random} also applies when condition \eqref{eq:logmoment} fails, for instance when $0<\PP[\alpha_0=0]<1$; in this case almost surely $\alpha_{n-1}=0$ for infinitely many $n$, and for such $n$ the bound \eqref{eq:vietabound} gives no information. The logarithmic condition \eqref{eq:logmoment} appears in Simon's theorem on the density of zeros; the relation of Theorem~\ref{thm:random} to this theorem and to Simon's conjecture that condition \eqref{eq:logmoment} can be dropped is discussed in Section~\ref{ss:density}.

The criterion of Theorem~\ref{thm:main} allows us to prove this conjecture in full, for arbitrary ergodic coefficients.

\begin{theorem}[Simon's conjecture]\label{thm:simon}
Let $\alpha_0,\alpha_1,\dots$ be a stationary ergodic sequence of random variables with values in $\D$, let $\PP[\alpha_0=0]<1$, and let $\nu_n=\frac1n\sum_{k=1}^{n}\delta_{z_{n,k}}$ be the normalized counting measure of the zeros of $\Phi_n$. Then almost surely the zeros of $\Phi_n$ concentrate at $\T$, and the measures $\nu_n$ converge weakly to a non-random probability measure on $\T$.
\end{theorem}

Here the concentration of zeros follows at once from the criterion: by Birkhoff's ergodic theorem, for small $\delta>0$ the coefficients with $|\alpha_j|>\delta$ occur with positive frequency, so there is always such a coefficient in the recent past.

\subsection{Structure of the paper}

Section~\ref{sec:survey} contains a survey of the literature and a discussion of the novelty of the results. In Section~\ref{sec:blaschke} we collect the necessary facts about the Blaschke products $\Phi_n/\Phi_n^*$, the Schur algorithm and Jensen's formula. Theorem~\ref{thm:main} and Proposition~\ref{prop:quant} are proved in Section~\ref{sec:proof}, and Theorems~\ref{thm:random} and~\ref{thm:simon} in Section~\ref{sec:random}.

\section{Survey of the literature and novelty of the results}\label{sec:survey}

Recall that $\nu_n=\frac1n\sum_{k=1}^{n}\delta_{z_{n,k}}$ is the normalized counting measure of the zeros of $\Phi_n$.

\subsection{Location of the zeros}\label{ss:location}

It is a classical fact that all the zeros of $\Phi_n$ lie in $\D$ \cite{Ger,Sim1,Sz}. By Fej\'er's theorem \cite{Fej}, the zeros lie in the convex hull of the support of $\mu$. There are no other restrictions on the zeros of a single polynomial: every monic polynomial of degree $n$ with all its zeros in $\D$ is the $n$-th orthogonal polynomial of some nontrivial probability measure on $\T$, namely, of a Bernstein-Szeg\H{o} measure \cite[Chapter~1]{Sim1}. Nor do the zeros have to approach the support of the measure: as we have already noted, $\Phi_n(z)=z^n$ for the Lebesgue measure. Moreover, Alfaro and Vigil \cite{AV}, answering a question of Tur\'an, constructed a measure for which the zeros of the polynomials $\Phi_n$, $n\ge1$, are dense in $\D$. Simon and Totik \cite{ST} extended this result as follows. Let $1\le n<N$ be fixed. Then for every monic polynomial $P$ of degree $n$ with all its zeros in $\D$ and for any points $a_1,\dots,a_{N-n}\in\D$ there is a measure such that $\Phi_n=P$ and $a_1,\dots,a_{N-n}$ are zeros of $\Phi_N$ (counted with multiplicities). They also constructed a universal measure, that is, a measure such that every probability measure on the closed disc $\overline{\D}$ is the weak limit of some subsequence of the sequence $(\nu_n)$. Thus, in general the zeros can behave arbitrarily, and it is a meaningful question under which conditions they approach the circle. The fine structure of the zeros is the subject of a series of papers by Simon, which begins with \cite{SimFine}; see also \cite[Chapter~8]{Sim1}.

\subsection{Sufficient conditions for concentration}\label{ss:sufficient}

In terms of the measure itself, a sufficient condition is given by Widom's theorem \cite{Wid} (see \cite[Theorem~6.3]{SimFoot}): if $\supp\mu\ne\T$, then for every $r<1$ the number of zeros of $\Phi_n$ in the disc $\{|z|<r\}$ is bounded uniformly in $n$.

In terms of the Verblunsky coefficients, the main source of results is Vieta's formula \eqref{eq:vieta}. Mhaskar and Saff \cite{MS} proved (we quote the statement from \cite[Theorem~1.1]{SimFine}) that if the limit $\lim_{n\to\infty}|\alpha_n|^{1/n}=b\in[0,1]$ exists and, in the case $b=1$, in addition $\frac1n\sum_{j<n}|\alpha_j|\to0$, then the measures $\nu_n$ converge weakly to the uniform measure on the circle $\{|z|=b\}$. If this limit does not exist, then the same conclusion with $b:=\limsup_{n\to\infty}|\alpha_n|^{1/n}$ holds along every subsequence $(n_j)$ such that $|\alpha_{n_j-1}|^{1/n_j}\to b$ (for $b=1$, under the same additional condition). For $b=1$ the concentration of zeros at $\T$ in this theorem is a consequence of condition \eqref{eq:vietacond}. The same condition is the basis of Simon's theorem on the density of zeros (Section~\ref{ss:density}) and of a recent result of Kozhan and \v{S}tampach \cite[Theorem~18]{KS} on the distribution of zeros in the case when the Verblunsky coefficients $\alpha_{n,N}$ depend on an additional parameter: there it is assumed that $|\alpha_{n-1,N}|^{1/n}\to1$. To the best of the author's knowledge, the conditions for concentration which are stated in terms of the Verblunsky coefficients and do not use any special structure of the sequence (as is done, for instance, for periodic coefficients \cite[Chapter~11]{Sim2}) have so far relied precisely on \eqref{eq:vietacond}, that is, on the last coefficient. A closely related question was settled by Alfaro, Bello-Hern\'andez and Montaner \cite[Theorem~2]{ABM}: the sum of the distances from the zeros to the circle $\sum_{k=1}^{n}(1-|z_{n,k}|)$ tends to infinity if and only if $\alpha_n\to0$.

\subsection{Random Verblunsky coefficients}

Orthogonal polynomials with random Verblunsky coefficients were first considered by Nikishin \cite{Nik} and Teplyaev \cite{Tep1,Tep2}, who studied the spectral type of the corresponding random measure; see also \cite{GT} and \cite[Chapters~10 and~12]{Sim2}. The zeros of such polynomials have been studied mostly on the local scale. Stoiciu \cite{Sto} considered independent coefficients uniformly distributed in a disc of radius less than one. He studied not the polynomials $\Phi_n$ themselves but the paraorthogonal polynomials, which are obtained if the last coefficient $\alpha_{n-1}$ is replaced by a random number of modulus one; all the zeros of a paraorthogonal polynomial lie on $\T$. Stoiciu showed that on the scale $1/n$ these zeros behave asymptotically like a Poisson point process. Davies and Simon \cite{DS} took the same random coefficients but studied the orthogonal polynomials $\Phi_n$ themselves, whose zeros lie inside $\D$. They proved that most of these zeros are very close to $\T$: for every integer $k\ge1$, almost surely only $O((\log n)^2)$ zeros of $\Phi_n$ lie in the disc $\{|z|<1-n^{-k}\}$. They also established the Poisson behaviour of the arguments of the zeros of $\Phi_n$. The dependence of the local statistics on the rate of decay of the random coefficients was studied by Killip and Stoiciu \cite{KSt}; independent Verblunsky coefficients also arise in the matrix models of Killip and Nenciu \cite{KN} for the circular $\beta$-ensembles.

\subsection{The density of zeros and Simon's conjecture}\label{ss:density}

If the measures $\nu_n$ converge weakly, then their limit is called the \emph{density of zeros}. The concentration of zeros at $\T$ means exactly that all the weak limit points of the sequence $(\nu_n)$ are supported on $\T$. Simon proved \cite[Theorem~10.5.19]{Sim2} (see also \cite[Section~6]{SimFoot}) that for stationary ergodic sequences of Verblunsky coefficients, in particular for i.i.d.\ coefficients, under the logarithmic condition \eqref{eq:logmoment} the density of zeros almost surely exists, is non-random and is supported on $\T$. The proof consists of two parts. The convergence of the moments $\int z^k\,d\nu_n$, $k\ge1$, is derived from the ergodic theorem (these moments are the normalized traces of the powers of the truncated CMV matrices) and does not use condition \eqref{eq:logmoment}. The condition itself is needed to get the concentration of zeros at $\T$ from Vieta's formula: it ensures that \eqref{eq:vietacond} holds almost surely.

Simon conjectured \cite[Conjecture~10.5.23]{Sim2} that condition \eqref{eq:logmoment} is superfluous: the density of zeros should exist as a measure on $\T$ in all cases except the trivial one, when $\alpha_0=0$ almost surely and $\Phi_n(z)=z^n$ (see the statement in \cite[Appendix~B]{FDG}). In the paper by Fang, Damanik and Guo \cite{FDG} it is noted that this conjecture remains open.

Theorem~\ref{thm:random} shows that for independent Verblunsky coefficients satisfying condition \eqref{eq:delta} the zeros concentrate at $\T$ without condition \eqref{eq:logmoment}, and indeed without any moment conditions at all. In particular, for i.i.d.\ coefficients with $\PP[\alpha_0=0]<1$ the logarithmic condition in Simon's theorem can be dropped: the convergence of the moments is still given by the ergodic theorem, the concentration of zeros at $\T$ is provided by Theorem~\ref{thm:random} instead of Vieta's formula, and a measure on $\T$ is uniquely determined by its moments. Thus, for i.i.d.\ coefficients Simon's conjecture is true. In the general ergodic case the same argument works with the criterion of Theorem~\ref{thm:main} in place of Theorem~\ref{thm:random}. This is Theorem~\ref{thm:simon}, which proves Simon's conjecture in full.

\subsection{Comparison with polynomials with random coefficients}

It is instructive to compare Theorem~\ref{thm:random} with the classical model of random polynomials $\sum_{k=0}^{n}\xi_kz^k$ with i.i.d.\ nondegenerate coefficients $\xi_k$. The concentration of the zeros of such polynomials at the unit circle has been studied since the paper by Shparo and Shur \cite{ShSh}; see also \cite{HN}. Ibragimov and the author showed \cite{IZ} that the zeros concentrate at the unit circle almost surely if and only if $\EE\log(1+|\xi_0|)<\infty$. Thus, in this model the logarithmic moment condition is both necessary and sufficient. For orthogonal polynomials with random Verblunsky coefficients the situation is different: by Theorem~\ref{thm:random}, for i.i.d.\ coefficients that are not almost surely zero no moment conditions are needed. The reason is that the Schur algorithm (see Section~\ref{sec:blaschke}) ``forgets'' the distant past exponentially fast (Lemma~\ref{lem:coef}), and a single coefficient among the last ones that is not too small already ensures concentration.

\subsection{Novelty of the results}

To the best of the author's knowledge, Theorem~\ref{thm:main} is new. It gives a necessary and sufficient condition for the concentration of zeros for an arbitrary sequence of Verblunsky coefficients, that is, for an arbitrary nontrivial probability measure on $\T$, whereas the previously known results provided only sufficient conditions: condition \eqref{eq:vietacond} on the last coefficient, the condition $\supp\mu\ne\T$ in Widom's theorem, the requirement that the sequence belong to some special class. For orthogonal polynomials the mechanism itself is also new: concentration is governed not by the last coefficient but by the presence of a coefficient in the recent past which is not too small. The bound of Proposition~\ref{prop:quant} is valid for every $n$ and contains no implicit constants.

Condition 2) of Theorem~\ref{thm:main} has a classical counterpart in the theory of power series. Let the series $\sum_{k\ge0}a_kz^k$ have radius of convergence one. By a theorem of Carlson \cite{Car} and Bourion \cite{Bou} (see also \cite[Theorem~I]{EF} and \cite{Fer}), its partial sums $\sum_{k=0}^{n}a_kz^k$ have $n-o(n)$ zeros in the disc $\{|z|\le R\}$ for every $R>1$ if and only if there is a sequence of indices $l_n\sim n$ such that $\log(1/|a_{l_n}|)=o(n)$, that is, if and only if the series has no Ostrowski gaps. In our case, by \eqref{eq:factor}, the zeros of $\Phi_n$ concentrate at $\T$ if and only if the reversed polynomials $\Phi_n^*$ have $n-o(n)$ zeros in the disc $\{|z|\le R\}$ for every $R>1$. Thus the two conditions on the coefficients have the same form, with the Taylor coefficients in one case and the Verblunsky coefficients in the other. However, Theorem~\ref{thm:main} is not a special case of the Carlson-Bourion theorem: in general the polynomials $\Phi_n^*$ are not partial sums of one power series, and their coefficients depend on the Verblunsky coefficients nonlinearly.

Theorem~\ref{thm:random} is new as well: it assumes neither that the coefficients are identically distributed, nor that they have any moments, nor that their distributions are regular; in particular, distributions with an atom at zero are allowed. For comparison, the results on the concentration of zeros for random coefficients mentioned above either use the logarithmic condition \eqref{eq:logmoment} or concern the specific model with the uniform distribution in a disc \cite{DS} (where, however, much finer statements about the zeros near the circle are obtained). Theorem~\ref{thm:simon} proves Simon's conjecture, which, to the best of the author's knowledge, was open until now.

At the same time, the tools used here are classical: the Schur algorithm in Khrushchev's form \cite{Khr,Schur}, the elementary inequality \eqref{eq:ph} for Blaschke factors, and Jensen's formula \cite{Jen}.

\section{Blaschke products and the Schur algorithm}\label{sec:blaschke}

In this section we collect the known facts that are used in the proofs. For any $u,v\in\D$
\begin{equation}\label{eq:ph}
\Bigl|\frac{u-v}{1-\bar uv}\Bigr|\le\frac{|u|+|v|}{1+|u||v|}\le|u|+|v|.
\end{equation}
This inequality is well known and is verified by a direct computation. Note that the middle expression increases in $|u|$ and in $|v|$ and is less than one. We also need the identity
\begin{equation}\label{eq:identity}
|1-\bar uv|^2-|u-v|^2=\bigl(1-|u|^2\bigr)\bigl(1-|v|^2\bigr),\qquad u,v\in\CC,
\end{equation}
which is obtained by expanding the squares.

By the definition of the reversed polynomial $\Phi_n^*$ we have
\begin{equation}\label{eq:factor}
\Phi_n(z)=\prod_{k=1}^{n}(z-z_{n,k}),\qquad\Phi_n^*(z)=\prod_{k=1}^{n}\bigl(1-\overline{z_{n,k}}\,z\bigr).
\end{equation}
The zeros of $\Phi_n^*$ are the points $1/\overline{z_{n,k}}$ (for those $k$ for which $z_{n,k}\ne0$), and all of them lie outside the closed disc $\overline{\D}$, since $|z_{n,k}|<1$. Put
\begin{equation}\label{eq:blaschke}
b_0\equiv1,\qquad b_n(z):=\frac{\Phi_n(z)}{\Phi_n^*(z)}=\prod_{k=1}^{n}\frac{z-z_{n,k}}{1-\overline{z_{n,k}}\,z}\,,\quad n\ge1.
\end{equation}
Functions of this form are called finite \emph{Blaschke products}. For $n\ge1$ the function $b_n$ is analytic in a neighbourhood of the closed disc $\overline{\D}$. Substituting $u=z_{n,k}$ and $v=z$ into \eqref{eq:identity}, we see that every factor in \eqref{eq:blaschke} has modulus less than one in $\D$ and equal to one on $\T$. Therefore for all $n\ge1$
\begin{equation}\label{eq:unimod}
|b_n(z)|<1\quad\text{for }z\in\D,\qquad|b_n(z)|=1\quad\text{for }z\in\T.
\end{equation}

Dividing the first equality in \eqref{eq:szego} by the second one, we get for all $n\ge0$ and $|z|\le1$
\begin{equation}\label{eq:schur}
b_{n+1}(z)=\frac{z\,b_n(z)-\overline{\alpha_n}}{1-\alpha_n\,z\,b_n(z)}\,,\qquad
z\,b_n(z)=\frac{b_{n+1}(z)+\overline{\alpha_n}}{1+\alpha_n\,b_{n+1}(z)}\,.
\end{equation}
The second formula is the first one solved for $z\,b_n(z)$; the denominators do not vanish by \eqref{eq:unimod}, since $|\alpha_n|<1$. In particular, $b_{n+1}(0)=-\overline{\alpha_n}$.

Since $b_0\equiv1$, the first formula in \eqref{eq:schur} allows us to build the functions $b_1,b_2,\dots$ one by one from the coefficients $\alpha_0,\alpha_1,\dots$ Conversely, the function $b_n$ determines $\alpha_{n-1}=-\overline{b_n(0)}$, then the second formula in \eqref{eq:schur} gives $b_{n-1}$, which determines $\alpha_{n-2}$, and so on: the function $b_n$ yields the Verblunsky coefficients in the reverse order $\alpha_{n-1},\alpha_{n-2},\dots,\alpha_0$. This is the Schur algorithm \cite{Schur}. The observation that, applied to the function $\Phi_n/\Phi_n^*$, it returns the Verblunsky coefficients in reverse order is due to Khrushchev \cite[formula~(7.11) and the proof of Theorem~7.4, p.~224]{Khr}; see also \cite[Proposition~9.2.3]{Sim2}. The last coefficients come first, and this is where the ``recent past'' of Theorem~\ref{thm:main} comes from.

We also need the classical Jensen formula \cite{Jen}. Let the function $f$ be analytic in a neighbourhood of the disc $\{|w|\le\rho\}$, $f(0)\ne0$, and let $a_1,\dots,a_m$ be the zeros of $f$ in this disc, counted with multiplicities. Then
\begin{equation}\label{eq:jensen}
\frac1{2\pi}\int_0^{2\pi}\log\bigl|f(\rho e^{i\theta})\bigr|\,d\theta=\log|f(0)|+\sum_{k=1}^{m}\log\frac{\rho}{|a_k|}\,.
\end{equation}
Zeros on the circle $\{|w|=\rho\}$ are allowed; their contribution to the sum is zero.

Let $0<s<1$ and $a\in\D$. Substituting $f(w)=\dfrac{w-a}{1-\bar aw}$ and $\rho=s$ into \eqref{eq:jensen}, we get
\[
\frac1{2\pi}\int_0^{2\pi}\log\biggl|\frac{s\,e^{i\theta}-a}{1-\bar a\,s\,e^{i\theta}}\biggr|\,d\theta=\log\max\{s,|a|\}
\]
(for $a=0$ this is obvious). Applying this equality to every factor of the product \eqref{eq:blaschke}, we obtain for all $n\ge1$
\begin{equation}\label{eq:meanlog}
\frac1{2\pi}\int_0^{2\pi}\log\bigl|b_n(s\,e^{i\theta})\bigr|\,d\theta=\sum_{k=1}^{n}\log\max\bigl\{s,|z_{n,k}|\bigr\}.
\end{equation}

\section{Proof of the criterion}\label{sec:proof}

Put
\[
M_n:=\max_{|z|\le1/2}|b_n(z)|,\qquad n\ge0.
\]
Then $M_0=1$, and for $n\ge1$ by \eqref{eq:unimod} we have $0<M_n<1$, so that $\log\frac1{M_n}>0$.

\begin{lemma}\label{lem:zeros}
For any $n\ge1$ and $r\in[0,1)$
\begin{equation}\label{eq:zeros}
N_n(r)\le\Bigl(\log\frac1q\Bigr)^{-1}\log\frac1{M_n}\,,\qquad q=\frac{1+2r}{2+r}\,.
\end{equation}
Moreover, the zeros of $\Phi_n$ concentrate at $\T$ if and only if
\begin{equation}\label{eq:Mn}
M_n^{1/n}\to1,\qquad\text{that is,}\qquad\log\frac1{M_n}=o(n)\qquad\text{as }n\to\infty.
\end{equation}
\end{lemma}

\begin{proof}
Let $n\ge1$, $r\in[0,1)$ and $|z|\le\frac12$. In the product \eqref{eq:blaschke} we drop the factors with $|z_{n,k}|>r$ (by \eqref{eq:ph} they are less than one in modulus), and to the others we apply inequality \eqref{eq:ph} with $u=z_{n,k}$ and $v=z$. Since the middle expression in \eqref{eq:ph} increases in $|u|$ and in $|v|$, we get
\[
|b_n(z)|\le\prod_{k:\ |z_{n,k}|\le r}\frac{|z|+|z_{n,k}|}{1+|z||z_{n,k}|}\le\biggl(\frac{\frac12+r}{1+\frac12r}\biggr)^{N_n(r)}=q^{N_n(r)},\qquad q=\frac{1+2r}{2+r}<1.
\]
Consequently, $M_n\le q^{N_n(r)}$, which is equivalent to \eqref{eq:zeros}. The constant $\log\frac1q>0$ does not depend on $n$, so \eqref{eq:Mn} implies that $N_n(r)=o(n)$ for every $r\in[0,1)$, that is, the zeros concentrate at $\T$.

Conversely, suppose that the zeros concentrate at $\T$, and let $r\in(0,1)$. By \eqref{eq:meanlog} with $s=\frac12$
\[
\log M_n\ge\frac1{2\pi}\int_0^{2\pi}\log\bigl|b_n(\tfrac12e^{i\theta})\bigr|\,d\theta=\sum_{k=1}^{n}\log\max\bigl\{\tfrac12,|z_{n,k}|\bigr\}\ge N_n(r)\cdot\log\tfrac12+\bigl(n-N_n(r)\bigr)\cdot\log r.
\]
The first inequality holds since the mean of $\log|b_n|$ over the circle $\{|z|=\frac12\}$ does not exceed $\log M_n$. In the second one, every zero with $|z_{n,k}|\le r$ contributes at least $\log\frac12$, and every other zero at least $\log r$. Thus
\[
\frac1n\log\frac1{M_n}\le\log2\cdot\frac{N_n(r)}{n}+\log\frac1r.
\]
Since $N_n(r)=o(n)$, the right-hand side tends to $\log\frac1r$, so that $\limsup\limits_{n\to\infty}\frac1n\log\frac1{M_n}\le\log\frac1r$ for every $r\in(0,1)$. Letting $r$ tend to one, we obtain \eqref{eq:Mn}.
\end{proof}

Thus Lemma~\ref{lem:zeros} replaces the zeros by the size of $b_n$ on the disc $\{|z|\le\frac12\}$, and by \eqref{eq:schur} the function $b_n$ itself is built from the Verblunsky coefficients taken in reverse order. The next lemma shows that $M_n$ is controlled from both sides by the recent coefficients.

\begin{lemma}\label{lem:coef}
For any $n\ge1$ the following inequalities hold:
\begin{enumerate}[label=\textup{\alph*)}]
\item $M_n\ge4^{-(n-1-j)}\,|\alpha_j|$ for every $j\in\{0,1,\dots,n-1\}$;
\item $M_n\le\displaystyle\sum_{j=0}^{n-1}2^{-(n-1-j)}\,|\alpha_j|+2^{-n}$.
\end{enumerate}
\end{lemma}

\begin{proof}
a) Let $m\ge0$ and $|z|=\frac12$. We apply inequality \eqref{eq:ph} to the second formula in \eqref{eq:schur} with $u=b_{m+1}(z)$ and $v=-\overline{\alpha_m}$; both points lie in $\D$ by \eqref{eq:unimod}, and $|1-\bar uv|=|1+\alpha_m\,b_{m+1}(z)|$. We get
\[
\tfrac12|b_m(z)|=|z\,b_m(z)|\le|b_{m+1}(z)|+|\alpha_m|\le2M_{m+1},
\]
since $|b_{m+1}(z)|\le M_{m+1}$ and $|\alpha_m|=|b_{m+1}(0)|\le M_{m+1}$. The function $b_m$ is analytic in a neighbourhood of the disc $\{|z|\le\frac12\}$, so by the maximum principle the maximum of $|b_m|$ over this disc is attained on the circle $\{|z|=\frac12\}$. Consequently, $\frac12M_m\le2M_{m+1}$, that is, $M_{m+1}\ge\frac14M_m$. Applying this inequality with $m=n-1,n-2,\dots,j+1$, we find
\[
M_n\ge4^{-(n-1-j)}M_{j+1}\ge4^{-(n-1-j)}\,|b_{j+1}(0)|=4^{-(n-1-j)}\,|\alpha_j|.
\]

b) Let $m\ge0$ and $|z|\le\frac12$. We apply inequality \eqref{eq:ph} to the first formula in \eqref{eq:schur} with $u=z\,b_m(z)$ and $v=\overline{\alpha_m}$; here $|u|\le\frac12|b_m(z)|$ and $|1-\bar uv|=|1-\alpha_m\,z\,b_m(z)|$. We get
\[
|b_{m+1}(z)|\le\tfrac12|b_m(z)|+|\alpha_m|,\qquad\text{whence}\qquad M_{m+1}\le\tfrac12M_m+|\alpha_m|.
\]
Applying the last inequality several times and recalling that $M_0=1$, we find
\[
M_n\le|\alpha_{n-1}|+\tfrac12M_{n-1}\le|\alpha_{n-1}|+\tfrac12|\alpha_{n-2}|+\tfrac14M_{n-2}\le\dots\le\sum_{j=0}^{n-1}2^{-(n-1-j)}\,|\alpha_j|+2^{-n}M_0.\qedhere
\]
\end{proof}

Thus the coefficient $\alpha_j$ enters the bounds for $M_n$ with a weight between $4^{-(n-1-j)}$ and $2^{-(n-1-j)}$, which is exponentially small in its ``age'' $n-1-j$.

\begin{proof}[Proof of Theorem~\textup{\ref{thm:main}}]
We first prove that condition 2) implies condition 1). To begin with, we show that in condition 2) we may assume in addition that $l_n\le n-1$. Put
\[
m_n:=\max\{j:\ l_j\le n-1\}.
\]
Since $l_j\to\infty$, the set on the right is finite; for sufficiently large $n$ it is nonempty, and $m_n\to\infty$ as $n\to\infty$. By the maximality of $m_n$
\[
l_{m_n}<n\le l_{m_n+1}.
\]
Since $l_m\sim m$, both numbers $l_{m_n}$ and $l_{m_n+1}$ are equivalent to $m_n$, and $n$ lies between them; hence $m_n\sim n$. Put $l'_n:=l_{m_n}$. Then $l'_n\le n-1$,
\[
l'_n=l_{m_n}\sim m_n\sim n\qquad\text{and}\qquad\log\frac1{|\alpha_{l'_n}|}=o(m_n)=o(n).
\]
Thus the sequence $(l'_n)$ satisfies condition 2) as well, and we may replace $l_n$ by $l'_n$.

So let $l_n\le n-1$. Applying Lemma~\ref{lem:coef}\,a) with $j=l_n$, we get
\[
\log\frac1{M_n}\le\log4\cdot(n-1-l_n)+\log\frac1{|\alpha_{l_n}|}=o(n),
\]
since both summands are $o(n)$. Thus \eqref{eq:Mn} holds, and by Lemma~\ref{lem:zeros} the zeros of $\Phi_n$ concentrate at $\T$, that is, condition 1) holds.

Conversely, let us prove that condition 1) implies condition 2). Put
\[
T_n:=\max\bigl\{2^{-n},\ 2^{-(n-1-j)}\,|\alpha_j|,\ j=0,\dots,n-1\bigr\}.
\]
The right-hand side of inequality b) of Lemma~\ref{lem:coef} is a sum of $n+1$ terms, each of which does not exceed $T_n$. Therefore
\[
M_n\le(n+1)\,T_n,\qquad\log\frac1{T_n}\le\log\frac1{M_n}+\log(n+1).
\]
Both summands on the right-hand side of the last inequality are $o(n)$, the first one by condition 1) and Lemma~\ref{lem:zeros}. Since $T_n<1$, it follows that $0<\log\frac1{T_n}=o(n)$. In particular, for all sufficiently large $n$ we have $\log\frac1{T_n}<n\log2$, that is, $T_n>2^{-n}$, and therefore
\[
T_n=2^{-(n-1-l_n)}\,|\alpha_{l_n}|\qquad\text{for some }l_n\in\{0,\dots,n-1\}.
\]
For such $n$
\[
\log2\cdot(n-1-l_n)+\log\frac1{|\alpha_{l_n}|}=\log\frac1{T_n}=o(n).
\]
Both summands on the left-hand side are nonnegative, so each of them is $o(n)$. This means that $l_n\sim n$ and $\log\frac1{|\alpha_{l_n}|}=o(n)$, that is, condition 2) holds (for the finitely many remaining values of $n$ the indices $l_n$ can be chosen arbitrarily).
\end{proof}

\begin{proof}[Proof of Proposition~\textup{\ref{prop:quant}}]
It suffices to combine \eqref{eq:zeros} with Lemma~\ref{lem:coef}\,a), which implies that
\[
\log\frac1{M_n}\le(n-1-j)\log4+\log\frac1{|\alpha_j|}\,.\qedhere
\]
\end{proof}

Proposition~\ref{prop:quant} is a quantitative form of the fact that condition 2) implies condition 1): it holds for every measure and every $n$, not only asymptotically.

\section{Random Verblunsky coefficients}\label{sec:random}

\begin{proof}[Proof of Theorem~\textup{\ref{thm:random}}]
Let $\tau_n$ be the largest number $k\in\{0,1,\dots,n\}$ such that each of the last $k$ coefficients $\alpha_{n-1},\alpha_{n-2},\dots,\alpha_{n-k}$ has modulus at most $\delta$. In particular, $\tau_n=0$ if $|\alpha_{n-1}|>\delta$; if $\tau_n<n$, then $|\alpha_{n-\tau_n-1}|>\delta$. We may assume that $p<1$, since condition \eqref{eq:delta} remains valid when $p$ is decreased. By the independence of the coefficients and condition \eqref{eq:delta}, for integers $k\le n$
\[
\PP[\tau_n\ge k]=\prod_{j=n-k}^{n-1}\PP\bigl[|\alpha_j|\le\delta\bigr]\le(1-p)^k,
\]
and for $k>n$ this probability is zero. Since $\tau_n$ takes integer values, it follows that $\PP[\tau_n\ge x]\le(1-p)^x$ for every real $x\ge0$. In particular, for any $c>0$
\[
\PP[\tau_n\ge c\log n]\le(1-p)^{c\log n}=n^{-c\log\frac1{1-p}}.
\]
Choose $c$ such that $c\log\frac1{1-p}>1$. Then $\sum_n\PP[\tau_n\ge c\log n]<\infty$, and by the Borel-Cantelli lemma almost surely, starting from some index, $\tau_n<c\log n$. For such $n$ that also satisfy the inequality $c\log n<n$, the index $j=n-\tau_n-1$ is nonnegative, $|\alpha_j|>\delta$ and $n-1-j=\tau_n$. Applying Proposition~\ref{prop:quant} with this $j$, we get
\[
N_n(r)\le\Bigl(\log\frac1q\Bigr)^{-1}\Bigl(c\log4\cdot\log n+\log\frac1\delta\Bigr),\qquad q=\frac{1+2r}{2+r}\,,
\]
simultaneously for all $r\in(0,1)$. This proves that $N_n(r)=O_r(\log n)$ almost surely.

Finally, let the $\alpha_n$ be i.i.d.\ and $\PP[\alpha_0=0]<1$. Then $\PP[|\alpha_0|>\delta]\to\PP[\alpha_0\ne0]>0$ as $\delta\downarrow0$, so that condition \eqref{eq:delta} holds with $p=\PP[|\alpha_0|>\delta]$ for sufficiently small $\delta>0$.
\end{proof}

\begin{remark}\label{rem:compare}
Let us compare Theorem~\ref{thm:random} with the sufficient condition \eqref{eq:vietacond}. Let the coefficients $\alpha_n$ be i.i.d. Then the relation $\log\frac1{|\alpha_n|}=o(n)$ holds almost surely if and only if $\EE\log\frac1{|\alpha_0|}<\infty$. Indeed, for i.i.d.\ random variables $\eta_n\ge0$ (possibly taking the value $+\infty$) the relation $\eta_n/n\to0$ holds almost surely if and only if $\EE\eta_1<\infty$: this follows from the Borel-Cantelli lemma, since the series $\sum_n\PP[\eta_n>\eps n]=\sum_n\PP[\eta_1>\eps n]$ converges for all $\eps>0$ if $\EE\eta_1<\infty$, and diverges for all $\eps>0$ if $\EE\eta_1=\infty$.

Thus, under the logarithmic condition \eqref{eq:logmoment} the zeros concentrate at $\T$ already by Vieta's formula. Theorem~\ref{thm:random} needs no moment condition at all: for i.i.d.\ coefficients its condition \eqref{eq:delta} means only that $\PP[\alpha_0=0]<1$. For instance, it applies when \mbox{$0<\PP[\alpha_0=0]<1$}, and then Vieta's formula gives nothing, since almost surely $\alpha_{n-1}=0$ for infinitely many $n$. The criterion of Theorem~\ref{thm:main} looks not at the last coefficient but at the recent past, and there a coefficient of normal size appears with overwhelming probability.
\end{remark}

\begin{proof}[Proof of Theorem~\textup{\ref{thm:simon}}]
Choose $\delta>0$ such that $p:=\PP[|\alpha_0|>\delta]>0$, and let $j_1<j_2<\dots$ be all the indices $j$ for which $|\alpha_j|>\delta$. By Birkhoff's ergodic theorem, almost surely the proportion of such indices among $0,1,\dots,n-1$ tends to $p$ as $n\to\infty$. Therefore there are infinitely many of them, $k/j_k\to p$ and, consequently, $j_{k+1}/j_k\to1$ as $k\to\infty$. For $j_k<n\le j_{k+1}$ put $l_n:=j_k$ (for $n\le j_1$ the index $l_n$ is arbitrary). Then as $n\to\infty$
\[
1>\frac{l_n}n\ge\frac{j_k}{j_{k+1}}\to1\qquad\text{and}\qquad\log\frac1{|\alpha_{l_n}|}<\log\frac1\delta=o(n),
\]
that is, condition 2) of Theorem~\ref{thm:main} holds, and the zeros concentrate at $\T$.

It remains to check the convergence of the moments. This was done by Simon (see Section~\ref{ss:density}), so we only outline the argument in our notation. By \eqref{eq:szego} we have $\Phi_{n+1}^*=\Phi_n^*\cdot(1-\alpha_n\,z\,b_n)$, so for $|z|<1$
\begin{equation}\label{eq:logphi}
\sum_{k=1}^{n}\log\bigl(1-\overline{z_{n,k}}\,z\bigr)=\log\Phi_n^*(z)=\sum_{j=0}^{n-1}\log\bigl(1-\alpha_j\,z\,b_j(z)\bigr).
\end{equation}
Here the functions under the logarithm signs are analytic in $\D$, have no zeros there and are equal to one at $z=0$; by their logarithms we mean the analytic branches that vanish at $z=0$. Let $m\ge1$. The coefficient of $z^m$ on the left-hand side equals $-\frac1m\sum_k\overline{z_{n,k}}^{\,m}=-\frac nm\,\overline{\int z^m\,d\nu_n}$. To find the coefficient of $z^m$ on the right-hand side, we expand the first formula in \eqref{eq:schur} and the logarithm in series:
\[
b_{j+1}(z)=\bigl(z\,b_j(z)-\overline{\alpha_j}\bigr)\sum_{i=0}^{\infty}\bigl(\alpha_j\,z\,b_j(z)\bigr)^i,\qquad
\log\bigl(1-\alpha_j\,z\,b_j(z)\bigr)=-\sum_{i=1}^{\infty}\frac{\bigl(\alpha_j\,z\,b_j(z)\bigr)^i}{i}\,.
\]
By the first formula $b_{j+1}(0)=-\overline{\alpha_j}$, and for $l\ge1$ the coefficient of $z^l$ in $b_{j+1}$ is a polynomial in $\alpha_j$, $\overline{\alpha_j}$ and the coefficients of $1,z,\dots,z^{l-1}$ in $b_j$. By induction on $l$, for $j\ge l$ it is a polynomial in $\alpha_{j-l},\dots,\alpha_j$ and their complex conjugates, the same for all such $j$. Therefore, by the second formula, for $j\ge m$ the coefficient of $z^m$ in the $j$-th summand of \eqref{eq:logphi} equals $F_m(\alpha_{j-m},\dots,\alpha_j)$, where $F_m$ is a polynomial in its arguments and their complex conjugates, the same for all $j$. The first $m$ summands do not depend on $n$, and $F_m$ is bounded on $\D^{m+1}$, so by the ergodic theorem almost surely for all $m\ge1$
\begin{equation}\label{eq:moments}
\int z^m\,d\nu_n\to-m\,\overline{\EE F_m(\alpha_0,\dots,\alpha_m)},\qquad n\to\infty.
\end{equation}
Let $\nu$ be a weak limit point of the sequence $(\nu_n)$; such points exist, since all the $\nu_n$ are supported on the compact set $\overline{\D}$. By the concentration of zeros, $\nu$ is a probability measure on $\T$, and its moments are equal to the non-random limits \eqref{eq:moments}. A measure on $\T$ is uniquely determined by its moments. Hence the limit point is unique and non-random, and the measures $\nu_n$ converge weakly to it.
\end{proof}

\section*{Declaration of generative AI and AI-assisted technologies}

The main results of this paper were obtained in the course of a long and continuous interaction with the large language model GPT-6 Astra (OpenAI). The text was prepared and edited with the assistance of the large language model Claude Opus 5.6 (Anthropic). After using these tools, the author reviewed and edited the content as needed and takes full responsibility for the content of the publication.

\end{document}